\documentclass[12pt]{amsart}

\usepackage{amssymb}
\usepackage{amsfonts}
\usepackage{amsmath}
\usepackage{amsthm}
\usepackage{graphicx}
\usepackage[all]{xy}
\xyoption{2cell}

\newtheoremstyle{continued}
{3pt}{3pt}{\itshape}{}
{\bfseries}{}{0.5em}{}

\newtheorem{lemma}{Lemma}[section]
\newtheorem{prop}[lemma]{Proposition}
\newtheorem{thm}[lemma]{Theorem}
\newtheorem{cor}[lemma]{Corollary}
\newtheorem{defi}[lemma]{Definition}
\newtheorem{rem}[lemma]{Remark}
\newtheorem{rems}[lemma]{Remarks}
\newtheorem{ex}[lemma]{Example}

\theoremstyle{continued}
\newtheorem*{ex_cont}{Example}
\theoremstyle{definition}

\newcommand{\vol}{\mbox{vol}}
\newcommand{\aff}{\mbox{aff}}
\newcommand{\mom}{\mbox{mom}}
\newcommand{\com}{\mbox{com}}
\newcommand{\bdy}{\mbox{bdy}}
\newcommand{\inr}{\mbox{int}}

\newcommand{\cx}{\mbox{cx }}

\begin{document}

\title{Weighting convex bodies} 
\author[G. Alm\'adi, R. J. MacG. Dawson, and G. Domokos] {Gerg\H o Alm\'adi, Robert J. MacG. Dawson, and G\'abor Domokos}
\address{Gerg\H o Alm\'adi, ELKH-BME Morphodynamics Research Group, Budapest University of Technology and Economics,
M\H{u}egyetem rakpart 1-3., Budapest, Hungary, 1111}
\email{gergo.almadi14@gmail.com}
\address{Robert J. MacG. Dawson, Dept. Mathematics and Computer Science, Saint Mary's University, Halifax, Nova Scotia B3H 3C3, Canada}
\email{rdawson@cs.stmarys.ca}
\address{G\'abor Domokos, Dept. of Morphology and Geometric Modeling and ELKH-BME Morphodynamics Research Group, Budapest University of Technology and Economics,
M\H uegyetem rakpart 1-3., Budapest, Hungary, 1111}
\email{domokos@iit.bme.hu}

\thanks{GD and GA: Support of the NKFIH Hungarian Research Fund grant 149429 is gratefully acknowledged.\\
GA: The gift representing the Albrecht Science Fellowship is gratefully acknowledged.}



\maketitle

\section{Introduction}

Consider a convex body $K \in \mathbb{R}^d$, equipped with an integrable function $\rho:K\rightarrow \mathbb {R}$, which we shall think of as mass density, and subject to a force $\rho(\vec{x}) \vec{g}$ at each point $\vec{x}$ of $K$. It has been known for centuries that the motion of $K$ is the same as if the force were concentrated at one point, the \emph{center of mass} 
$$\com(K,\rho) :=  \dfrac{\int_K \vec{x}\rho(\vec{x}) d\vec{x}}{\int_K \rho(\vec{x}) d\vec{x}}\;.$$

We will suppose $K$ to be, at any moment, in contact with an immovable supporting hyperplane perpendicular to $\vec{g}$. Following a common convention in convexity theory, we will call any intersection of $K$ with a supporting hyperplane a \emph{face}, whether the codimension of the affine hull is 1 or not. ($K$ and $\emptyset$ are also considered as faces, but this is irrelevant here.) 

We see that $(K,\rho)$ can rest in equilibrium on a face $F$ if and only if the orthogonal projection of $\com(K,\rho)$ into $\aff F$ lies in $F$ (we will say $\com(K,\rho)$ is \emph{above} $F$.) This is true both for polytopes (where the affine hull $\aff F$ must have codimension 1 if the equilibrium is to be stable) and smooth bodies (where, for stability, certain curvature conditions must be met.)

\begin{rem}\label{Fallrem}
If $\mathcal{A}$ and $\mathcal{B}$ are faces of codimension 1 of a polytope $\mathcal{P}$, with intersection $E$ of codimension 2, let $H$ be the hyperplane through $E$ perpendicular to $\mathcal{A}$. Then $\mathcal{P}$ can fall from $\mathcal{A}$ onto $\mathcal{B}$ if and only $\com(\mathcal{P},\rho)$ and $\mathcal{A}$ are on opposite sides of $H$. (Falls onto other faces may be possible as well.) In particular, the dihedral between $\mathcal{A}$ and $\mathcal{B}$ must be obtuse.
\end{rem}

   Various papers \cite{ADDR, CG, DF1} have considered polytopes which are \emph{potentially monostable}---that is, have an internal point $p$ that is above only one face $F$. If $K$ is given a density distribution such that $\com(K,\rho) = p$, then such a $(K,\rho)$ is \emph{monostable}: it can rest in stable equilibrium only on $F$. Such distributions, of course, do not always exist (see Remark \ref{Fallrem}. Moreover, each such tip constrains the center of mass to be in a halfspace, and the intersection of these may be empty. If a polytope does have such a point, it is not unique: the closure of the set of such points for a given pattern of falls is a convex polytope, the \emph{loading zone}.\\ 

   Of particular interest are the \emph{naturally monostable} polytopes, which are monostable when $\mu$ is uniform. It is known \cite{DPR} that no planar disc is naturally monostable. In three dimensions, a naturally monostable polyhedron can have as few as fourteen facets (Reshatov, \cite{Resh}), but the only known lower bound appears to be four, shown impossible by Conway \cite{JHC2RD}. A simplex can be naturally monostable in ten dimensions \cite{Dawson} but not eight \cite{DF2}: the nine-dimensional case is still open.\\

   Conway claimed \cite{CG} that potentially monostable tetrahedra exist; this was recently studied by the authors and K. Reg\H{o}s in \cite{ADDR}, where it was shown (among other results) that any potentially monostable tetrahedron has a path of three edges with obtuse dihedrals, and may be weighted to be monostable on any facet.  Such a tetrahedron must have a path of three edges $\overline{AB}, \overline{BC}, \overline{CD}$ with obtuse dihedral angles. If, \emph{e.g.}, $\mathcal{A}$ is the face opposite vertex $A$, etc., the possible falling patterns are:
\begin{eqnarray*}
	&(I)&: \mathcal{C} \rightarrow \mathcal{D} \rightarrow \mathcal{A} \rightarrow \mathcal{B}\\
	&(II)&: \mathcal{C} \rightarrow \mathcal{D} \rightarrow \mathcal{A} \leftarrow \mathcal{B}\\
	&(III)&: \mathcal{C} \rightarrow \mathcal{D} \leftarrow \mathcal{A} \leftarrow \mathcal{B}\\
	&(IV)&: \mathcal{C} \leftarrow \mathcal{D} \leftarrow \mathcal{A} \leftarrow \mathcal{B}.\\
\end{eqnarray*}
 Each of the four patterns involves three falls, each constraining the center of mass to be in a specific open halfspace. The loading zone is the intersection of these three open halfspaces and the tetrahedron itself. The tetrahedron will be monostable on a face if and only if the center of mass lies in the corresponding loading zone.\\

The second author and C. Wright, when graduate students at Cambridge in the 1980s, attempted to build models of monostable tetrahedra from split bamboo and lead, one of which has survived. The ``Cambridge model'' placed on a hard flat surface,apparently demonstrates a Type II falling pattern.  However, recent experiments (see the video \cite{SUM}, around $7'00''$) verify that it relies on momentum and is in fact stable on two faces.\\ 

The authors of this paper recently constructed a model, the \emph{Bille},  that is genuinely monostable with a Type II falling pattern \cite{ADD}.  However, it required even more extreme materials, a carbon fibre skeleton and a tungsten carbide weight, to obtain the desired center of mass. \footnote{It has been claimed \cite{Lovell} that the loaded dice used by professional cheaters are often weighted with materials such as mercury, platinum, and gold. The authors are not in a position to verify this claim from personal experience.}\\ 

It may be of theoretical, and even practical, interest to know how low the density of the weight or weights can be while still achieving the desired center of mass; in this paper, we largely answer this question, and develop some theory relevant to more detailed solutions to the problem. If arbitrary regions of $K$ could be massless, this problem would be trivial: we therefore assume a minimum density, arbitrarily set as 1, so that the weighting is represented by an integrable function $\rho:K\rightarrow [1,R(\rho)]$, where $R(\rho)$, the \emph{density ratio}, is the supremum of $\rho$ on $K$.  \\

Given a body $K$ and a single desired center of mass $\vec{p}\in K$, let $R_{\min}(K,\vec{p})$ be the least density ratio of any $\rho$ with $\com(K,\rho)=\vec{p}$. We will say that any $\rho$ achieving this density ratio is $\vec{p}$-\emph{optimal}. We will show in section \ref{MainRes} that there is a unique $\vec{p}$-optimal weighting, that it takes only two density values, and that the boundary between the light and heavy regions is a hyperplane through $\vec{p}$. In general, computing this hyperplane and the resulting density ratio is quite difficult, but in section \ref{Deg3} we will give a fast algorithm to find this if $\vec{p}$ is close enough to a degree-$d$ vertex that the optimal high-density region is a simplex. This algorithm involves linear algebra and finding a root of a degree-$d$ polynomial: given the computation of square and cube roots as a primitive operation, it is exact for dimension $d\leq 4$. As an example, we find the minimal density ratio needed to bring the center of mass of a dodecahedron to the unique internal vertex of its loading region.\\

In section \ref{LZ} we consider the more general problem when $p$ is not completely specified, but allowed to range over a convex loading zone $Z$. We will show that the function $D:\vec{p} \mapsto R_{\min}(K,\vec{p})$ is strictly convex on all of $K$. Using this, we derive tests that can often show that a specified point minimizes the density ratio over $Z$. As an example, we show that the weight found in section \ref{Deg3} is the lowest-density weight (with no restriction on the center of mass) that can make a dodecahedron monostable.

\section{Existence and uniqueness of optimal weightings}\label{MainRes}

Define the \emph{mass} of a body $K$ with mass distribution $\rho:K\rightarrow \mathbb{R}^+$ as  
$$m(\rho) := \int_K \rho(\vec{x}) d\vec{x},$$ 
and the \emph{moment} as 
$$\mom(\rho) := \int_K \vec{x} \rho(\vec{x}) d\vec{x}.$$ 
These are linear: 
$m(a\rho+b\varrho) = am(\rho)+bm(\varrho)$ and  $\mom(a\;\rho+b\;\varrho) = a\;\mom(\rho)+ b\;\mom(\varrho)$. The center of mass is given by 
$$\com(\rho) := \frac{\mom(\rho)}{m(\rho)};$$ 
this is not linear, so we shall work with the moment where possible. The \emph{density ratio} of a mass distribution, $R(\rho)$, is defined to be 
$$R(\rho) := \frac{\max_{\vec{x}\in K} \rho(\vec{x})}{\min_{\vec{x}\in K} \rho(\vec{x})}.$$ 
The \emph{characteristic function} $\chi_L$ which has unit density in a body $L$ and density 0 outside is a useful tool for constructing mass distributions. For brevity we write $\vol(K)$ for $m(\chi_K)$, $\mom(K)$ for $\mom(\chi(K)$, and $\com(K)$ for $\com(\chi_K)$.\\

For $p \in K$, let $\mathcal{D}(K,\vec{p})$ be the set of density distributions $\rho$ on $K$ such that $\com(\rho)=\vec{p}$. Clearly $R(\rho)$ can only be 1 if $\rho$ is constant, in which case $\vec{p} = \com(K)$.  Moreover, if $R(\rho)$ is finite, there must exist $r_{\min}$ and $r_{\max}$ such that, for all $\vec{x}\in K$, $r_{\min} \leq \rho(\vec{x}) \leq r_{\max}$. We may therefore assume, without loss of generality, that $r_{\min}=1$ and $r_{\max}=R(\rho)$. The main goal of this paper is to minimize $R(\rho)$ over $\mathcal{D}(K,\vec{p})$ where $\vec{p}$ is a specified point, or in a specified subset $L \subset K$.\\

 We define $K_{p,u}$ to be the body $K \cap \{\vec{x}: (\vec{x}-\vec{p})\cdot \vec{u} \geq 0\}$, and call the $K_{p,u}$ \emph{halfbodies}. (We will usually take $\vec{p}=0$ and write $K_u$ for $K_{p,u}$.)  Following Lutwak \cite{Lut96}, we define 
$$M^+(K) := \{\mom(K_{u}): \vec{u}\in S^{d-1}\}.$$ 
Haberl and Schuster \cite{HS} call the body bounded by $M^+(K)$ a ``nonsymmetric moment body,'' though the asymmetry is in the definition only: as $\mom(K_u)+ \mom(K_{-u}) = \mom(K)$, 
$M^+(K)$ is centrosymmetric about $\mom(K)$. Lutwak (\emph{op. cit.}) shows that the body is convex. 

\begin{rem} The reader is warned that there are related but different constructions in the convexity literature, starting with Petty's \emph{centroid surface} \cite{Pet61} 
$$\Gamma K := \left \{\frac{1}{\vol(K)}[\mom(K_u)-\mom(K_{-u})]: \vec{u}\in S^{d-1}\right \}$$
which can be defined by a sublinear support function 
$$h(\vec{u})=\frac{1}{\vol{K}}\int_K |\vec{u}\cdot \vec{x}| d\vec{x}.$$ 
This differs only by a dilatation from the \emph{moment surface}
$$MK := \left \{\mom(K_u)- \mom(K_{-u})): \vec{u}\in S^{d-1}\right \}.$$
These surfaces are always convex  and (by construction) centrally symmetric about $\com(K)$. The folklore also contains a non-symmetrized centroid surface
$$C^+(K) := \{\com(K_u)):\vec{u}\in S^{d-1}\} $$
This surface (or, rather, the body it bounds) is not in general convex: B\"{o}r\"{o}czky \cite{BorPerCom} ascribes this observation to Vlad Yaskin, and illustrative counterexamples are easily found.
\end{rem}

\begin{prop}\label{Unique}
Given a convex body $K$  with with $\vec{0}\in \inr (K)$, $\com(K) \neq \vec{0}$ there is a unique unit vector $\vec{u}$ and $t\in (0,1)$ such that $(1-t)\com(K_u) + t \com(K) = \vec{0}$.
\end{prop}
\begin{proof} Clearly $(1-t)\com(K_u) + t\; \com(K) = \vec{0}$ if and only if $\mom(K_u) = -c\; \mom(K)$ for some $c>0$ (take $c = \frac{(1-t) m(K_u)}{t\;m(K)}$). But the nonsymmetric moment body is convex, so $M^+(K)$ is starshaped about $\vec{0}$ and has a unique intersection $\mom(K_u)$ with the ray $\{-c\;\mom(K):c\in \mathbb{R}^+\}$.  
\end{proof}

\begin{rem} This proposition is nonalgorithmic: it demonstrates the existence of the appropriate $\vec{u}$ but does not construct it. We shall partially fill this gap in the next section with Theorem \ref{WeightAlgorithm} 
\end{rem}

\begin{defi}\label{Betadef}
For a convex body $K$ with $\vec{0}\in \inr (K)$, define a distribution $\beta_{K}$ on $K$ as follows. If $\vec{0}=\com(K)$, then $\beta_K = \chi_K$. If $\vec{0} \neq \com(K)$, let $\vec{u}$, $K_u$, and $t$ be as in Proposition \ref{Unique}; then 
$$
\beta_K = t \chi_K + \frac{(1-t) m(K_u)}{t\;m(K)}\chi_{K_u}.
$$
\end{defi}

\begin{thm}\label{Optimal}
Given a convex body $K$ with $\vec{0} \in \inr\;(K)$ and $\com(K)\neq 0$, the density ratio $R$ is minimized over $\mathcal{D}(K,0)$ by $\beta_{K}$, and any other $\rho$ minimizing $R$ differs from $\beta_K$ on a set of measure 0.
\end{thm}
\begin{proof}By construction, $\mom(\beta_K)= \com(\beta_K) = \vec{0}$, so $\beta_K \in \mathcal{D}(K,0)$. We also see that for all $\vec{x}\in K$, 
$\beta_K(\vec{x})$ is either $1$ or $R(\beta_K)$. Thus, if $\rho$ minimizes $R(\rho)$ over $\mathcal{D}(K,0)$, we have $1 \leq \rho(\vec{x}) \leq R(\beta_K)$. Let $\delta^+ = (\beta_K-\rho)\chi_{K_{u}}$ and $\delta^- = (\rho-\beta_K)\chi_{K_{-u}}$. By construction, both $\delta^+$ and $\delta^-$ are nonnegative, and 
$$\beta_K + \delta^- = \rho + \delta^+.$$

Select a basis in which $\vec{e}^{\,1} = -\frac{\com(K)}{|\com(K)|}$ and for $2\leq j \leq d$, the $\vec{e}^{\,j}$ are perpendicular to $u$ and each other. By hypothesis, $\mom(\beta_K) = \mom(\rho) = \vec{0}$. But then, by additivity,
\begin{eqnarray}\label{MomentsEqual}
\vec{0} &=& \mom(\beta_K-\rho)\notag \\ 
  &=& \int_K \vec{x} (\beta_K(\vec{x}) - \rho(\vec{x})) d\vec{x} \label{MomsEqual}\\
  &=& \int_K \vec{x} (\beta_K(\vec{x}) - \rho(\vec{x})) d\vec{x}.\notag
\end{eqnarray}
For $j>1$ we have $\mom(\beta_K)_j = \mom(\rho)_j = 0$, and \eqref{MomsEqual} follows trivially. For $j=1$, \eqref{MomsEqual} is equivalent to
\begin{equation}
 \int_{K_u} x_1 \delta^+(x) d\vec{x} =\mom(\beta_K)_1 = \mom(\rho)_1    =  \int_{K_{-u}} x_1 \delta^-(x) d\vec{x}. \label{Mom1Equal}
\end{equation}
But $x_1 > 0$  on $\inr(K_u)$  and $x_1 < 0$ on $\inr(K_{-u})$. Thus \eqref{Mom1Equal} is equivalent to
\begin{equation}\label{BothNonNeg}
0 = \int_{K_u} |x_1| \delta^+(x) d\vec{x} + \int_{K_{-u}} |x_1| \delta^-(x) d\vec{x} 
\end{equation}
and yet both integrands of \eqref{BothNonNeg} are non-negative. Thus both integrals are 0, $\delta^+$ and $\delta^-$ are 0 almost everywhere, and $\rho = \beta_K$ almost everywhere.
\end{proof}

\begin{rems}\hfill
\begin{enumerate}
  \item This result can trivially be extended to $\mathcal{D}(K,\vec{x})$.\\
  \item If we think of $\beta_K$ as the weighting 
$$\beta_K(x) = \begin{cases} \delta : x\in L\\ 1: x \in K\setminus L \end{cases} $$
for some $\delta \geq 1$, then $K_u$ is the only \emph{body} that generates the weighting.
   \item The proof generalizes a famous puzzle problem about how much beer one must drink from a can in order to make the center of mass (of the can and its contents) as low as possible. Martin Gardner \cite{MG} credits Walter van B. Roberts with discovering both the problem and the calculus-free solution that inspires this proof. Versions of the problem also appears elsewhere, \emph{e.g.} as supplementary problem III.30 of \cite{Blu}.
\end{enumerate}
\end{rems} 
 
\begin{ex}\label{Ex1D} To bring the center of mass of the interval $[0,1]$ to the point $p = 0.1$ using a weight of  minimal uniform density requires a weight $K_u$ supported on $[0,0.1]$, with length $1/10$. We have a ratio of distances between centers of mass
$$s = \frac{p-\com(K_u)}{\com(K)-p} = \frac{0.1-0.05}{0.5-0.1} =1/8.$$ 
The density ratio is thus 
$$\frac{\vol(K)}{s \vol(K_u)}+ 1 = \frac{1}{(1/8)(1/10)}+1 = 81.$$
\end{ex} 
 
The following useful result follows immediately from the uniqueness of the body $K_u$:
\begin{cor}\label{SymCor}
If the pair $(K,\vec{p})$ is fixed by some group $G$ of symmetries, $G$ also fixes the shape, density, and center of mass of the optimal weight.
\end{cor} 

 \begin{ex}\label{Cubes}
Suppose we wish to weight the unit square $[0,1]^2$ to bring the center of mass to the point $p = (\frac{1}{10},\frac{1}{10})$. Then, by symmetry and Theorem \ref{Optimal} , the weighted region must be the triangle with vertices $\{(0,0),(\frac{1}{5},0),(0,\frac{1}{5})\}$, which has area $\frac{1}{50}$. It has center of mass $(\frac{1}{15},\frac{1}{15})$, and $t_u = \frac{1/30}{4/10} = \frac{1}{12}$. To bring the center of mass to $p$, a density ratio $(\frac{1}{50}\frac{1}{12})^{-1} + 1  = 601$ is required. 

To bring the center of mass to $(0.1,0.5)$ with minimal density ratio, we use a rectangular weight $[0,0.1]\times[0,1]$ and density ratio 81; this is essentially Example \ref{Ex1D}.

Similarly, if we wish to bring the center of mass of a unit cube  $[0,1]^3$ to the point $(0.1,0.1,0.1)$, the shape of the optimal weight is the tetrahedron with vertices 
$\{(0,0,0),(0.3,0,0),(0,0.3,0), (0,0,0.3)\}$.  
It has volume $9/2000$ and $t_u=1/16$, and the density ratio must be at least $3556\frac59$. Borrowing results from lower dimensions, we can bring the center of mass to $(0.1,0.1,0.5)$ with a density ratio of 601, and to $(0.1,0.5,0.5)$ with a density ratio of 81.\\
\end{ex}

As we might expect, moving the center of mass close to a vertex of a body is much harder than moving it close to an edge or face. In general, in $\mathbb{R}^d$, moving the center of mass to within $\epsilon$ of a vertex/edge/face of codimension $n\leq d$ requires a weight of density $O(\epsilon^{-(n+1)})$. 

\begin{ex}
In \cite{ADD}, we assumed the results of Theorem \ref{Optimal} and Corollary \ref{SymCor} to obtain, for a point $\vec{p}$ at a distance $h$ inside the boundary of a unit sphere, 
$$ R_K (\vec{p}) =  \frac{16-16h+12h^3-3h^4}{3h^3(4-h)} .$$
\end{ex}

\section{Optimal Weighting Near Degree-$d$ Vertices}\label{Deg3}

Suppose that the body $K$ has a degree-$d$ vertex $\vec{k}^{\;0}$, adjacent to vertices $\vec{k}^{\;1},\ldots,\vec{k}^{\;d}$, and natural center of mass $\com(K)$. (An important example is  that of a $d$-simplex. in which case  $\com(K) = \sum_{i=0}^d \frac{1}{d+1}k_i$.) 

\begin{prop}\label{SimplexWeight}
Suppose $K$ is a simplex with vertices  $\vec{k}^{\;0},\ldots,\vec{k}^{\;d}$. Then the minimum-density weight $W$ bringing the center of mass to the point $\vec{p}$ with K-barycentric coordinates  $\vec{p} = \sum_{i=0}^d p_i \vec{k}^{\;i}$ is a simplex sharing the vertex $\vec{k}^{\;j}$ iff, for $i\neq j$, we have $p_i < \frac{1}{d+1}$.
\end{prop}

 \begin{figure}[h!]\label{SimpWeight}
    \centering
    \includegraphics[width=10cm]{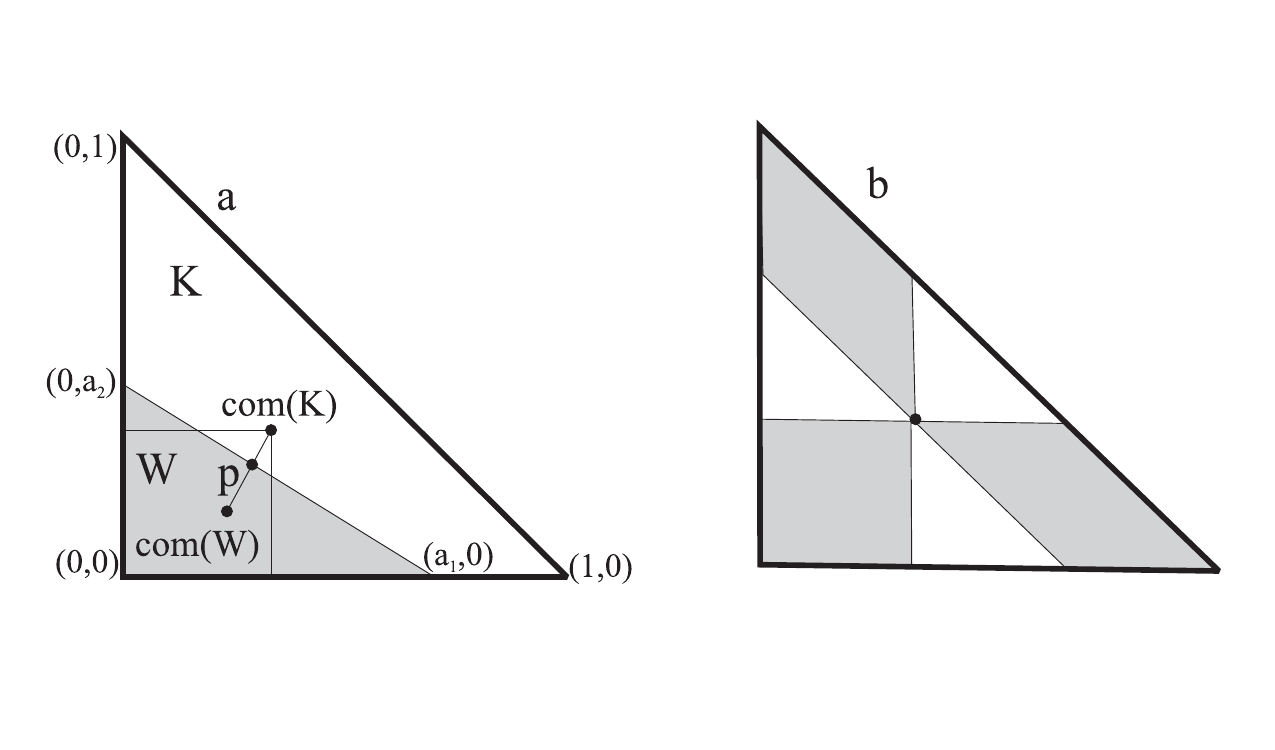}
    \caption{Conditions for the minimal-density weight $W=K_u$ of a simplex $K$ to be a simplex}
   \label{SimpWeight}
 \end{figure}

\begin{proof} The weighted region $W$ is a simplex containing (WLOG) $\vec{k}^{\;0}$ if and only if its other vertices are $\vec{w}^{\;i} = (0,\cdots,a_i,\cdots,0)$ where $0<a_i\leq 1$. Equivalently, 
\begin{equation}\label{Bary}
\com(W)=\left(\frac{a_1}{d+1},\ldots,\frac{a_d}{d+1}\right)\mbox{ with }0<a_1,\cdots,a_d\leq 1
\end{equation}.
 But $\vec{p}$ lies on the segment from $\com(K)$ to $\com(W)$,so \eqref{Bary} holds iff 
$0 < p_1,\ldots,p_d \leq \frac{1}{d+1}.$ (figure \ref{SimpWeight} $a$.) Applying this set of inequalities for each set of $d$ vertices gives the desired result (see figure \ref{SimpWeight}$b$.)
\end{proof}

\begin{thm}\label{WeightAlgorithm} Let $K$ be the simplex with vertices $\{\vec{0},\vec{e}^{\;1},\ldots,\vec{e}^{\;d}\}$. Let $\vec{p}$ be the point 
$\sum p_ie^{\;i}$, and assume that $0<p_j < \frac{1}{d+1}$, so that the weight $W = K_u$ is a simplex sharing the vertex $\vec{w}^{\;0}= \vec{0}$. Define 
\begin{equation}\label{Linear}
L_i(t) :=  (d+1)p_i + ((d+1)p_i-1)t\;.
\end{equation} 
Then the other vertices $\{\vec{w}^{\;i}: 1\leq i\leq d\}$ of $W$ are given by 
\begin{equation}\label{WeightFormula}
(\vec{w}^i)_j = 
\begin{cases}
L_i(t) &: i=j\\
0      &: i\neq j .
\end{cases}
\end{equation}
where $t$ is the least positive solution of the degree-$d$ polynomial equation
\begin{equation}\label{Planarity}
\prod_{i=1}^d L_i(t) = \sum_{j=i}^d \left(  p_j \prod_{i\neq j}L_i(t) \right )
\end{equation}
\end{thm}   
\begin{proof}
We have $\com(K) = (\frac{1}{d+1},\ldots,\frac{1}{d+1})$, and $\com(\beta) = \vec{p}$. Thus, for some $t>0$, we have $\com(W) = p + t(p - \com(K))$,
$$(\com(W))_i = p_i + (p_1-\frac{1}{d+1})t,$$
and thus
$$ (\vec{w}^i)_i = (d+1)(\com(W))^i = L_i(t).$$
Let $V_i := \cx \left (\{\vec{0}\}\cup \{\vec{w}^j:i\neq j\}\cup \{p\}\right )$. 
The point $\vec{p}$ is in the plane of the $\{\vec{w}^i\}$ iff the $V_i$ form a dissection of $W$. But $d! \vol(W) = \prod_{i=1}^d L_i(t)$ while $d! \vol(V_i) = \left( \prod_{i\neq j}L_i(t) \right ) p_j$, yielding \eqref{Planarity}.\\
It remains only to determine which root of \eqref{Planarity} corresponds to the unique weight guaranteed by Theorem \ref{Optimal}. The ray 
$\{\vec{p}+ t (\vec{p}-\com(K)):t\geq 0\}$ is inside $K$ for small positive $t$ but eventually leaves; if exactly one root corresponds to a point inside $W$, it must be the least positive root.
\end{proof}

\begin{ex}
When $d=2$, $0< p_1,p_2 < \frac{1}{3}$, \eqref{WeightFormula} becomes 
$$
(3p_1+ (3p_1-1)t)(3p_2 +(3p_2-1)t)= (3p_1 +(3p_1-1)t)p_2 + (3p_2 +(3p_1-1)t)p_1
$$
from which we obtain
$$(9p_1p_2 - 3p_1 - 3p_2 + 1)t^2 + (12p_1p_2 - 2p_1 - 2p_2)t + 3p_1p_2 = 0.$$
We have 
$$t_- = \frac{p_1+p_2 -6p_1p_2 - \sqrt{(3p_1-1)(3p_2-1)p_1p_2 + (p_1-p_2)^2}}{(3p_1-1)(3p_2 -1)}.$$ 
Plugging in and simplifying,
\begin{eqnarray*}  
(w^1)_1 &=& 3p_1 + \frac{p_1+p_2 -6p_1p_2 - \sqrt{(3p_1-1)(3p_2-1)p_1p_2 + (p_1-p_2)^2}}{3p_2 -1},\\ (w^1)_2&=&0;\\ (w^2)_1 &=& 0,\\
(w^2)_2 &=& 3p_2 + \frac{p_1+p_2 -6p_1p_2 - \sqrt{(3p_1-1)(3p_2-1)p_1p_2 + (p_1-p_2)^2}}{3p_1-1}.
\end{eqnarray*}
\end{ex}

{\bf Other weightings and bodies:} Once the origin has been set, all the calculations of Theorem \ref{WeightAlgorithm} are affine; the basis vectors $\{e^i\}$ may thus be chosen arbitrarily. It is thus sometimes possible to apply the algorithm to reweighting a non-uniform simplex with center of mass not at $(\frac{1}{d+1},\ldots,\frac{1}{d+1})$ or even a polytope that is not a simplex but has a degree-$d$ vertex, with edges joining $\vec{k}^{\;0}$ to each of $\vec{k}^{\;1}\,\ldots,\vec{k}^{\;d}$.  To do this, use coordinates with $\vec{k}^0 = 0$ and $\vec{e}^{\;i} = \vec{k}^{\;i} -\vec{k}^0$. If $\com(K) = \sum g_i\vec{e}^{\;i}$, construct the ``virtual simplex'' $K^{\triangle}$ with non-origin vertices $\{\vec{0}\}\cup \{(d+1)g_i\vec{e}^{\;^i}\}$. If the point $\vec{p}$ satisfies the conditions of the theorem, and if the vertices of the computed weight lie on the corresponding edges of $K$, then $W$ is the minimum-density weight bringing the center of mass of $K$ to $\vec{p}$.\\

\begin{ex}\label{Dodec} It is known \cite{DF1} that a regular dodecahedron $\mathcal{D}$ has five monostable loading regions for each face, corresponding to different falling patterns. All sixty are congruent. Each is bounded by the stable face, a plane perpendicular to the opposite face, and two planes perpendicular to adjacent faces. If the stable face lies in the $xy$ plane with the vertex of interest at the origin and one edge on the positive $x$ axis, the three adjacent vertices are (to six decimal places):
\begin{eqnarray*} \vec{v}^{\;1} &=& (1, 0, 0);\\
 \vec{v}^{\;2} &=& (-0.309017, 0.951057, 0);\\
\vec{v}^{\;3} &=& (-0.309017, -0.425325, 0.850651)
\end{eqnarray*}
and the center of $\mathcal{D}$ is $\vec{g} = (0.5, 0.688191, 1.113516)$.  Linear algebra and/or spherical trigonometry (details omitted) gives the four vertices of the loading region as
\begin{eqnarray*} \vec{\ell}^{\;0} &=& (0,0,0);\\
  \vec{\ell}^{\;1} &=& (0.27639, 0, 0);\\
 \vec{\ell}^{\;2} &=& (-0.085410, 0.262866, 0),\\
 \vec{\ell}^{\;3} &=& (0.095491, 0.131433, 0.065716),
\end{eqnarray*}
where $\vec{\ell}^{\;1}$ and $\vec{\ell}^{\;2}$ lie on the corresponding edges and $\vec{\ell}^{\;3}$ is interior. We will compute the shape and density of the minimal-density weight that brings the combined center of mass to the point $\vec{\ell}^{\;3}$. (In the next section we will show that this is in fact optimal for the entire loading region.)\\ 

\begin{figure}[h!]
     \centering
    \includegraphics[width=12cm]{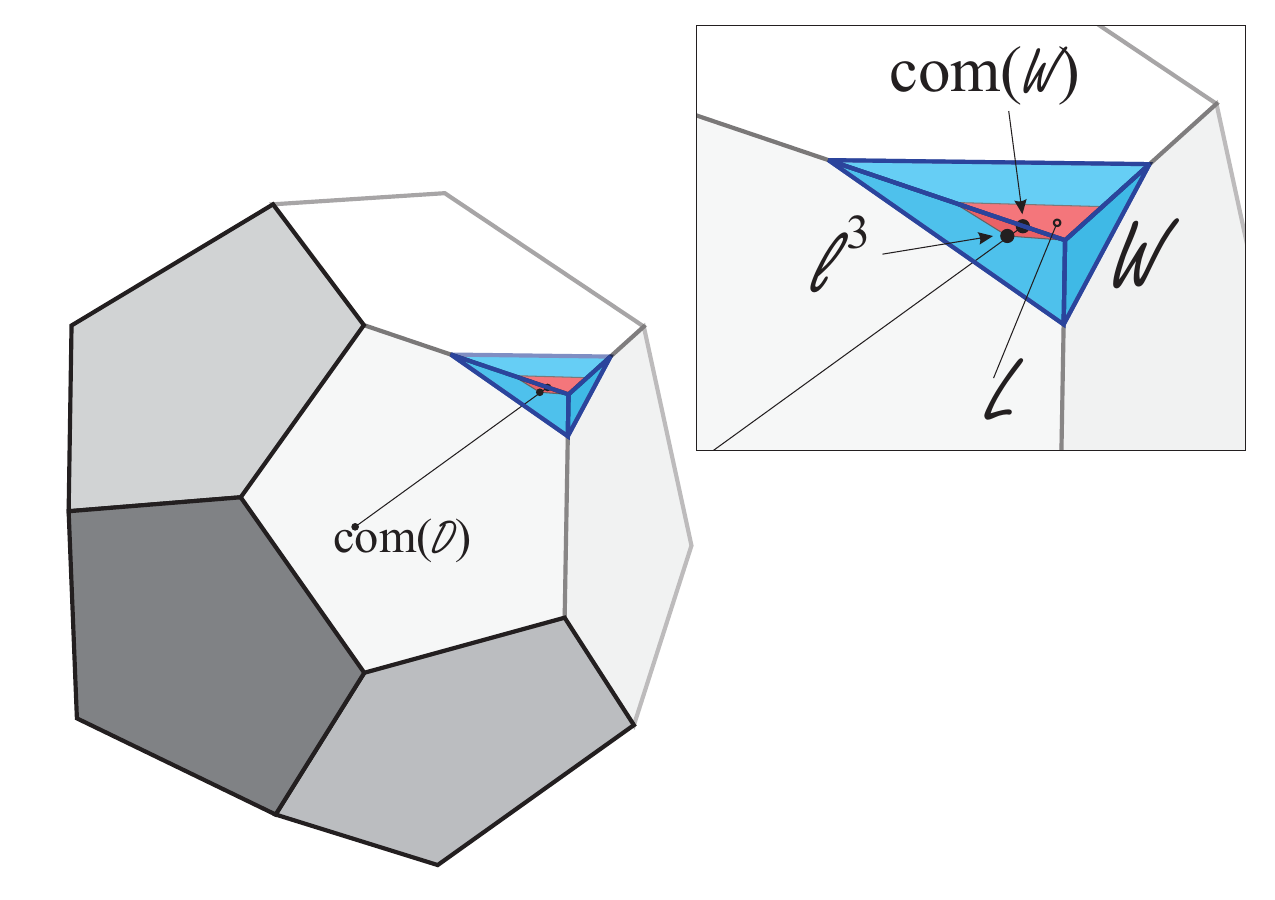}
     \caption{The optimal weighting for a monostable regular dodecahedron}
    \label{DodecLabeled}
\end{figure}

We first note that we cannot use Corollary \ref{SymCor} as we did in Example \ref{Cubes}: $\mathcal{D}$ has a high degree of symmetry but the point $\vec{\ell}^{\;3}$ does not share it. By Theorem \ref{Optimal}, $\mathcal{W}$ must be a homogeneous polyhedron bounded by $\bdy\; \mathcal{D}$ and a plane through $\vec{\ell}^{\;3}$, such that 
\begin{equation}\label{ComW}
\com(\mathcal{W})= \vec{\ell}^{\;3}+t(\vec{\ell}^{\;3}-\com(\mathcal{D})).
\end{equation}
As $\{\vec{v}^{\;1},\vec{v}^{\;2},\vec{v}^{\;3}\}$ form a basis for $\mathbb{R}^3$,  we can express $\vec{\ell}^{\;3}$ and $\vec{\ell}^{\;3}-\com(\mathcal{D})$ as
\begin{equation}\label{EllCoords}
\vec{\ell}^{\;3}= 0.172745 \vec{v}^{\;1}+ 0.172745\vec{v}^{\;2}+ 0.0772542\vec{v}^{\;3};
\end{equation}
\begin{equation}\label{DeeCoords}
\com(\mathcal{D}) = 1.309016 \vec{v}^{\;1} + 1.309016 \vec{v}^{\;2}+ 1.309016 \vec{v}^{\;3}).
\end{equation}
The virtual tetrahedron $\mathcal{D}^\triangle$ has vertices 
\begin{eqnarray*}
\vec{d}^{\;0} &=& \vec{0};\\
\vec{d}^{\;1} &=& (4\times1.309016) \vec{v}^{\;1} =(5.23606,0,0);\\
\vec{d}^{\;2} &=& (4\times1.309016) \vec{v}^{\;2} =(-1.61803, 4.97979,0);\\
\vec{d}^{\;3} &=& (4\times1.309016) \vec{v}^{\;3} =(-1.61803,-2.22660,4.45354).
\end{eqnarray*}

Substituting \eqref{EllCoords} and \eqref{DeeCoords} into \eqref{Linear} and \eqref{Planarity} we get the cubic equation
$$-101.782 t^3 + 27.9984 t^2 - 2.14672 t + 0.036886 = 0$$
which has roots
$$\{t_1 = 0.024086, t_2 = 0.098967, t_3 = 0.152029\}.$$
Substituting the smallest root into \eqref{ComW} gives the center of mass as  
$$\com(\mathcal{W})(t_1)= 0.145377 \vec{v}^{\;1} + 0.145377 \vec{v}^{\;2}+ 0.0475855\vec{v}^{\;3}.$$ The coefficients all lie in $[0,0.25]$, so $\mathcal{W}(t_1)$ lies within $\mathcal{D}$. (In contrast, it may be verified that for $\mathcal{W}(t_2)$ and $\mathcal{W}(t_3)$ at least one component is negative.) The tetrahedral weight $\mathcal{W}(t_1)$ has vertices
\begin{eqnarray*}
\vec{W}^0(t_1) &=& \vec{0};\\ 
\vec{W}^1(t_1) &=& (4\times 0.145377) \vec{v}^{\;1} = (0.581508,0,0);\\ 
\vec{W}^2(t_1) &=& (4\times 0.145377) \vec{v}^{\;2} = (-0.179696, 0.553047, 0);\\ 
\vec{W}^3(t_1) &=& (4\times 0.0475855) \vec{v}^{\;3} = (-0.058819, -0.080957,0.161915).
\end{eqnarray*}

By Theorem \ref{WeightAlgorithm} , $\com (\chi(\mathcal{D}) + \delta \chi(\mathcal{W}(t_1))= \vec{\ell}^{\:_3}$ iff 
$$\delta  = \frac{\vol(\mathcal{D})}{t_1\vol(\mathcal{W}(t_1))} = \frac{7.66312}{0.024086\times 0.00867868} = 36659.0$$
The total density $\delta+1$ of the weighted region is thus approximately $36660$, and this is optimal for center of mass $\vec{\ell}^{\:_3}$.\\ 
\end{ex}

\section{Some results on loading zones}\label{LZ}
Suppose that we are not interested in bringing the center of mass to a specific point, but only to within a given region -- for instance, a \emph{loading zone} of a potentially monostable polyhedron -- using a mass distribution with the smallest possible density ratio. We let $R_K(-)$ be the function
$$\vec{p}\mapsto \min_{\rho\in\mathcal{D}(K,\vec{p})}R(\rho).$$

\begin{thm}\label{ConvexThm} 
The function $R_K(-)$ is strictly convex. 
\end{thm}
\begin{proof} Suppose there exist density distributions $\rho_0,\rho_1$ on $K$, each with minimum value $1$ and maximum value $R$. Then $\rho_t := t \rho_0 + (1-t) \rho_1$ has minimum value at least $1$ and maximum value at most $R$; and 
$$\com(\rho_t) = \frac{ t m(\rho_0)\com(\rho_0) + (1-t) m(\rho_1)\com(\rho_1)} { t m(\rho_0) + (1-t) m(\rho_1)}; $$
and this lies in $\cx\{\com(\rho_0),\com(\rho_1)\}$, so the function is convex.

To see that the convexity is strict, note that if $\rho_0, \rho_1$ are optimal weightings for their centers of mass $p_i$, they are binary weightings of the form $\beta_{K-p_i}$. The weighted regions have different centers of mass, so do not coincide; thus $\rho_t$ is not binary, and not optimal. It follows that $R_K(\com(\rho(t))) < R$. 
\end{proof}

Given a body $K$, we define $B_r(K)$ to be the set of centers of mass reachable by distributions with density ratio at most $r$:
$$B_r(K) := \{x \in K: R_K(x) \leq r\}.$$ 
By the above theorem, it follows that $B_{r}(K)$ is strictly convex.
 
\begin{cor}\label{ConvCor}
Given a convex body $K$ in $\mathbb{R}^d$ and a convex subset $L$, there is a unique distribution $\mu_{\min}(L)$ minimizing the density ratio over all mass distributions $\mu$ such that $\com(K,\mu) \in L$. If $\com(K)\in L$, then $\mu_{\min}$ is uniform and $R(\mu_{\min})=1$; otherwise the center of mass is on the boundary of $L$.
\end{cor}
\begin{proof} If the convex $L$ intersects $B_r(K)$ and does not intersect $B_{r'}(K)$ for any $r'<r$, then $L$ intersects only $\bdy(B_r(K)$, and must do so in a single point.
\end{proof}

We now give three tests, also corollaries to Theorem \ref{ConvexThm}, that may allow us to show, if a point $\ell$ in a subset $L\subseteq K$ minimizes the density ratio over points in $K$, that this is so. The first test applies when $L$ is a ray and $\ell$ its vertex.\\

\begin{cor}[Extrapolation Test]\label{ExtrapTest1}
Given a convex body $K$ in $\mathbb{R}^d$, and points $\vec{u},\vec{v} \in K$, with $R_K(\vec{v}) < R_K(\vec{u})$, then, for all $t>0$, $R_K((1+t)\vec{u} - t \vec{v}) > R_K(\vec{u})$.
\end{cor}
\begin{proof} By the theorem, the function $t \mapsto R_K((1+t)\vec{u} - t\vec{v})$ is convex for $(1+t)\vec{u} - t\vec{v} \in K$; the result follows immediately. 
\end{proof}  

The second test applies when $L$ is a cone, and $\ell$ its vertex.
\begin{cor}[Cone Extrapolation Test]\label{ExtrapTest2} Given a convex body $K$  in $\mathbb{R}^d$, and points $\vec{\ell}, \vec{k}^{\;1},\ldots \vec{k}_n \in K$, with $R_K(\vec{k}^{\;1}),\cdots R_K(\vec{k}^{\;n}) < R_K(\vec{\ell})$, then, for $x$ in the cone at $\vec{\ell}$ generated by $\{2\vec{\ell}-\vec{k}^{\;1},\ldots,2\vec{\ell}-\vec{k}^{\;n}\}$, we have that $R_K(\vec{x}) > R_K(\vec{\ell})$.  
\end{cor} 
\begin{proof} There exists $\vec{k}\in\cx\{\vec{k}^{\;1},\ldots,\vec{k}^{\;n}\}$ such that $\vec{x} = (1+t)\vec{\ell}- t \vec{k}$ for some $t>0$. By the convexity of the function, $R_K(\vec{x})< R_K(\vec{k}^{\;i}) <R_K(\vec{\ell})$ for some $i$; an application of the first Extrapolation Test gives the result.
\end{proof}

\begin{figure}[h!]
    \centering
    \includegraphics[width=10cm]{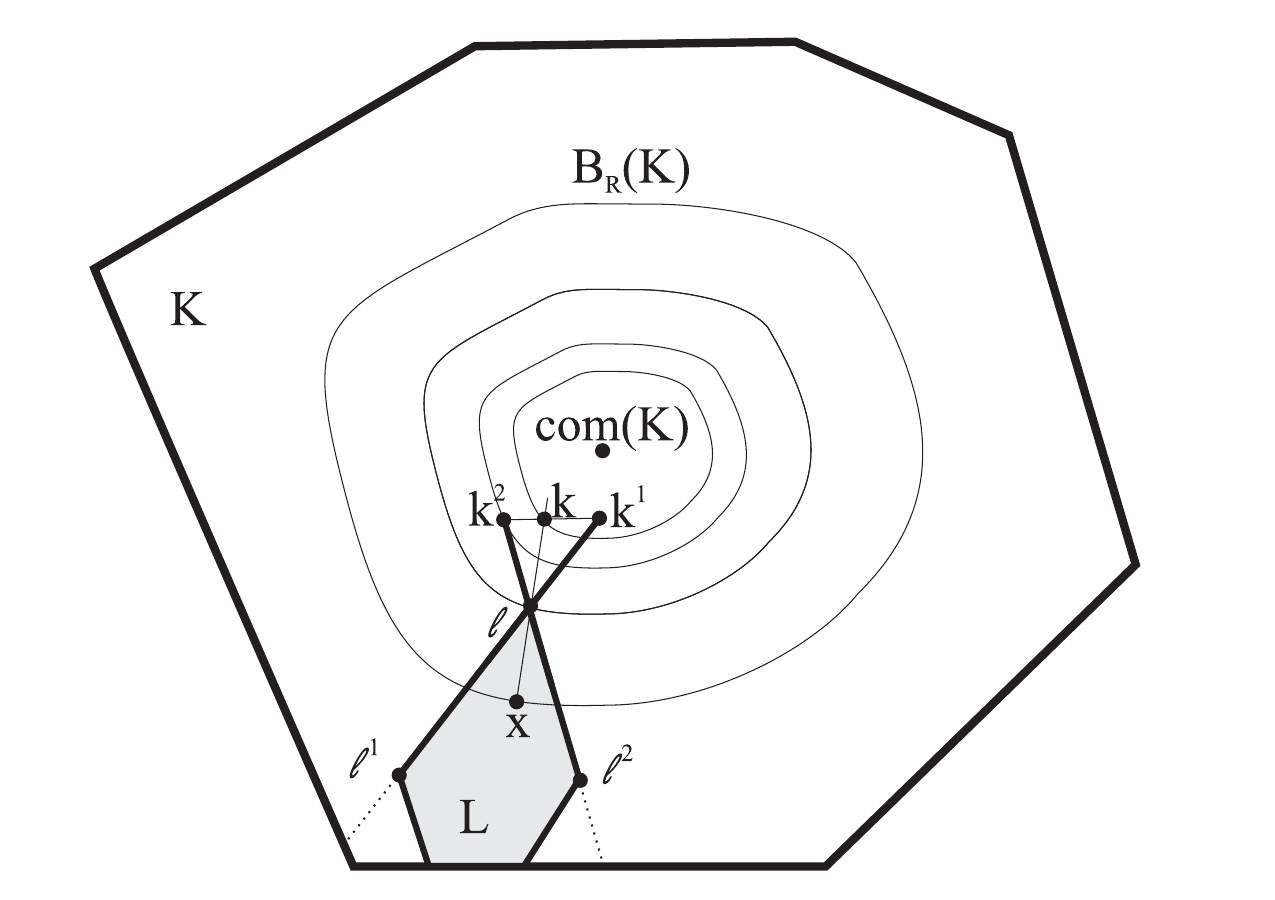}
    \caption{Extrapolation tests}
     \label{ExtrapTest}
\end{figure}

Finally, the third test applies when $L$ is any polytope subset of $K$ and $\ell$ any vertex of $L$.
\begin{cor}[Polytope Extrapolation Test]\label{ExtrapTest3} Given a convex body $K$  in $\mathbb{R}^d$, and a polytope $L\subset K$, let $\vec{\ell}$ be a vertex of $L$ and $\{\vec{\ell}^{\;1},\ldots,\vec{\ell}^{\;n}\}$ the adjacent vertices. If there exists $t>0$ such that for each $\vec{\ell}^{\; i}$, we have  $R_K((1+t)\vec{\ell} - t\vec{\ell}^{\;i}) < R_K(\vec{\ell})$,  then  $R_K(-)$ is minimized over $L$ at $\vec{\ell}$. (Figure \ref{ExtrapTest}
\end{cor}
\begin{proof} Take $\vec{k}^{\;i} := (1+t)\vec{\ell} - t\vec{\ell}^{\;i}$ in the Cone Extrapolation Test; $R_K(-)$ is minimized at $\vec{\ell}$ over the entire cone generated by the $\vec{\ell}^{\; i}$, which contains $L$.
\end{proof}

\begin{ex_cont}[\textbf{\ref{Dodec}, continued.}]
We assumed at the start of the example that the point in the loading zone $L$ that minimized the density ratio would be the internal vertex $\ell^{\;3}$: we now justify this. Recall that $R_K(\vec{\ell}^{\;3}) \approx 36660$. If, for $i=0,1,2$ we define $\vec{k}^{\;i} := 1.1 \vec{\ell}^{\;3} - 0.1 \vec{\ell}^{\;i}$ and repeat the calculation, we get $R_K(\vec{k}^{\;0}) \approx 25802$, while $R_K(\vec{k}^{\;1})$ and  $R_K(\vec{k}^{\;2}) \approx 30430$.  As these are less than $R_K(\vec{\ell}^{\;3})$, the unique minimum over $L$ is obtained by placing the overall center of mass at $\vec{\ell}^{\;3}$.
\end{ex_cont}

\end{document}